\documentclass[a4paper,12pt]{article}
\usepackage[margin=27mm]{geometry}
\usepackage{amsmath,amssymb,amsthm}
\usepackage{microtype}
\usepackage{tikz, comment}
\usetikzlibrary{arrows.meta}
\usepackage[numbers,sort&compress]{natbib}
\usepackage[hidelinks]{hyperref}

\usepackage[textsize=tiny,textwidth=2cm,color=green!50!gray]{todonotes}

\newcommand{\doi}[1]{\href{https://doi.org/#1}{doi:\nolinkurl{#1}}}

\newtheorem{theorem}{Theorem}
\newtheorem{lemma}[theorem]{Lemma}

\newtheorem{observation}[theorem]{Observation}

\theoremstyle{definition}

\DeclareMathOperator{\boxi}{box}
\DeclareMathOperator{\cubi}{cub}
\definecolor{figureblue}{HTML}{244C69}
\definecolor{figureorange}{HTML}{9F4226}
\definecolor{figuregray}{HTML}{53606A}
\definecolor{figuregreen}{HTML}{2C674A}
\definecolor{figureplum}{HTML}{624877}
\tikzset{
  figure edge/.style={-{Latex[length=2.2mm]},semithick},
  figure dot/.style={circle,fill,inner sep=1.7pt},
  figure vertex/.style={circle,draw=figureblue,semithick,minimum size=7mm,inner sep=1pt}
}
\title{Boxicity, degeneracy, and maximum degree}
\author{%
  Atrayee Majumder\thanks{Last affiliation: University of West Bohemia, Pilsen, Czech Republic
    (\href{mailto:atu.tua@gmail.com}{\nolinkurl{atu.tua@gmail.com}}).}
  \and
  Rogers Mathew\thanks{Indian Institute of Technology, Hyderabad, India
    (\href{mailto:rogers@cse.iith.ac.in}{\nolinkurl{rogers@cse.iith.ac.in}}).}
}
\date{}
\hypersetup{
  pdftitle={Boxicity, degeneracy, and maximum degree},
  pdfauthor={Atrayee Majumder and Rogers Mathew}
}

\begin{document}
\begingroup
\makeatletter
\let\@fnsymbol\@alph
\maketitle
\makeatother
\endgroup

\begin{abstract}
The boxicity of a graph is the smallest integer $d$ such that it is the intersection graph of axis-parallel $d$-dimensional boxes.
We prove that a graph with degeneracy $k$ and maximum degree $\Delta$ has boxicity $O(k\log\Delta )$.
This refines the sharp $O(\Delta\log\Delta)$ upper bound in Groenland, Montgomery, Nenadov, and Sauermann [arXiv, 2026], whose work settled the corresponding poset-dimension problem four decades after the work of F\"uredi and Kahn [Order, 1986].
\end{abstract}

\section{Introduction}
We consider simple, finite, and undirected graphs throughout. For a graph $G$, we use $V(G)$ to denote its vertex set and $E(G)$ to denote its edge set. For any two distinct vertices $u, v \in V(G)$, we call $uv$ a \emph{nonedge} if $uv\notin E(G)$. For a positive integer $m$, we shall use $[m]$ to denote the set $\{1, 2, \ldots , m\}$. All logarithms in this manuscript are to the base $2$, unless indicated explicitly.

\subsection*{Box representation of graphs}
A graph $G$ is an \emph{intersection graph} of sets from a family $\mathcal{F}$ if its vertices can be mapped to $\mathcal{F}$ such that two vertices in $G$ have an edge between them if and only if the sets from $\mathcal{F}$ that are representing those two vertices have a non-empty intersection.  When these sets are closed intervals on the real line, their intersection graph is called an \emph{interval graph}. It is easy to see that not all graphs are interval graphs; any cycle on 4 or more vertices is not an interval graph. Roberts~\cite{Roberts} generalized the notion of interval graphs by introducing notions of boxicity and cubicity in 1969. Let $d \geq 0$ be an integer. 
An \emph{axis-parallel $d$-dimensional box} or a \emph{$d$-box} $B =(R_1,\ldots, R_d)$, where each $R_i$ is a closed interval on the real line, is the Cartesian product $R_1 \times R_2 \times \cdots \times R_d$. If each $R_i$ is a unit length interval, we call $B$ a \emph{$d$-cube}. 
The \emph{boxicity} of a graph $G$, denoted $\boxi(G)$, is the minimum non-negative integer $d$ such that $G$ is an intersection graph of $d$-boxes. A \emph{$d$-box representation} of $G$ is a mapping $f_G$ of each vertex in $G$ to a $d$-box in $\mathbb{R}^d$ such that for every two distinct vertices $u, v$ in $G$, $uv$ is an edge  in $G$ if and only if $f_G(u)$ intersects $f_G(v)$. It is not difficult to see that a graph $G$ can have multiple $d$-box representations $f_G$. Replacing $d$-boxes with $d$-cubes above  give the definitions of \emph{cubicity} and \emph{$d$-cube representation}. We use $\cubi(G)$ to denote the cubicity of $G$. Since every cube representation is a box representation, $\boxi(G)\le\cubi(G)$. From their definitions, it follows that  complete graphs have boxicity as well as cubicity equal to $0$. An interval graph has boxicity at most $1$. A $1$-box representation of an interval graph is also known as an \emph{interval representation}. 
Below we give an alternate definition of boxicity. Given graphs $G_1, \ldots , G_d$ with $V := V(G_1) = \cdots =  V(G_d)$, we define $G := G_1 \cap \cdots \cap G_d$ as the graph with $V(G) = V$ and $E(G) = E(G_1) \cap \cdots \cap E(G_d)$. Given a $d$-box representation  of a graph $G$, projecting the $d$-boxes into each of the $d$-axes gives rise to $d$ interval graphs, say $I_1, \ldots , I_d$, with $G = I_1 \cap \cdots \cap I_d$.  
Thus, for a graph $G$, $\boxi(G) \leq d$ if and only if there exist $d$ interval graphs $I_1, \ldots , I_d$ such that  $G = I_1 \cap \cdots \cap I_d$. A similar statement holds for cubicity using unit interval graphs.

\subsection*{Poset dimension}

A \emph{partially ordered set} (or \emph{poset}) $P=(X,\preceq)$
consists of a nonempty ground set $X$ and a reflexive, antisymmetric,
and transitive relation $\preceq$ on $X$. Two elements $x,y\in X$
are \emph{comparable} if $x\preceq y$ or $y\preceq x$. A partial
order is \emph{total} if every pair of distinct elements is comparable.
A \emph{linear extension} of $P$ is a total order
$L=(X,\preceq_L)$ such that $x\preceq_L y$ whenever $x\preceq y$. A nonempty family $\mathcal{L}$ of linear extensions of $P$ is a
\emph{realizer} of $P$ if, for every $x,y\in X$,
\[
    x\preceq y
    \quad\Longleftrightarrow\quad
    x\preceq_L y \text{ for every } L\in\mathcal{L}.
\]
The \emph{dimension} of $P$, denoted $\dim(P)$, is the minimum
cardinality of a realizer of $P$. 
The \emph{underlying comparability graph} of $P$, denoted by $G_P$,
is the simple undirected graph on $X$ in which two distinct vertices
are adjacent if and only if they are comparable in $P$. A graph
$G$ is a \emph{comparability graph} if $G=G_P$ for some poset $P$
on $V(G)$. 
Let $b(\Delta) := \max \{\boxi(G):\mbox{G is a graph with maximum degree }\Delta\}$, $b(k, \Delta) := \max \{\boxi(G):\mbox{G is a graph with degeneracy } k \mbox{ and maximum degree }\Delta\}$, $d(\Delta) := \max \{\dim(P):P \mbox{ is a poset, } G_P \mbox{ has maximum degree }\Delta\}$, $d(k, \Delta) := \max \{\dim(P):P\mbox{ is a poset, } G_P \mbox{ has degeneracy } k \mbox{ and maximum degree }\Delta\}$. 
The theorem stated below follows directly from the results~\cite[Theorem 1]{ABC} and \cite[Theorem 3]{ABC} by Adiga, Bhowmick, and Chandran: 
\begin{theorem}[\cite{ABC}]
\label{thm:pdimVSbox}
(i) $b(\Delta) = \Theta(d(\Delta))$, and (ii) $b(k, \Delta) = \Theta(d(k, \Delta))$.
\end{theorem}

\subsection*{Our result}
Let $G$ be a graph with $V(G) := \{v_1, \ldots , v_n\}$. A total ordering $(v_1, v_2, \ldots, v_n)$ of $V(G)$ is a \emph{$k$-degenerate ordering} if each $v_i$ has at most $k$ neighbors $v_j$ with $j > i$ in the ordering. We say a graph is \emph{$k$-degenerate} if it has a $k$-degenerate ordering. Equivalently, if a graph is $k$-degenerate then every nonempty induced subgraph has a vertex of degree at most $k$ within it and repeatedly deleting a vertex of degree at most $k$ and listing vertices in the order of deletion gives the $k$-degenerate ordering.
The minimum positive integer $k$ for which $G$ is $k$-degenerate is called the \emph{degeneracy} of $G$. 
Let $G$ be a graph on $n$ vertices with maximum degree $\Delta$ and degeneracy $k$. 
Adiga, Chandran, and Mathew~\cite{ACM} proved that  $\cubi(G) = O(k\log n)$. Adiga, Bhowmick, and Chandran~\cite{ABC} related boxicity with poset dimension as noted in Theorem  \ref{thm:pdimVSbox} which enabled them to borrow the known bounds on poset dimension to show that (i) $\boxi(G) = O(\Delta \log^2 \Delta)$, and (ii) there exist graphs with maximum degree $\Delta$ having boxicity $\Omega(\Delta \log \Delta)$. The corresponding results in poset dimension are due to F\"uredi and Kahn \cite{FK} from the year 1986 and Erd\H{o}s, Kierstead, and Trotter \cite{EKT} from the year 1991. The question of bridging the gap between (i) and (ii) has attracted considerable attention in the literature. Erdős et al. \cite{EKT} identified it as “an important topic for further research”. Wang \cite[page~52]{wang2015combinatorial} further emphasized the difficulty of the problem, describing it as “one of the most challenging (and probably quite difficult) problems in dimension theory”. Scott and Wood \cite{SW} in the year 2020 improved (i) to show that $\boxi(G) = O(\Delta \log^{1 + o(1)} \Delta)$. Very recently, in September 2026, Groenland, Montgomery, Nenadov, and Sauermann~\cite{GMNS} have claimed to finally bridge the gap between (i) and (ii) by proving  $\boxi(G) = O(\Delta\log\Delta)$. Scott and Wood~\cite[Section~6]{SW} asks ``What is the maximum boxicity of $k$-degenerate graphs with maximum degree $\Delta$?''. We answer this question by showing that the factor $k$ in the bound of Adiga et al.\cite{ACM} and the logarithmic dependence on $\Delta$ in the bound of Groenland et al.\cite{GMNS} can be attained simultaneously.

\begin{theorem}\label{thm:main}
Let $k, \Delta$ be integers with $k \geq 1$ and $\Delta \geq 2$. Let $G$ be a graph with degeneracy $k$ and maximum degree $\Delta$. Then, $\boxi(G)=O(k\log\Delta )$. 
\end{theorem}
When $\Delta \leq 1$, it is easy to see that $G$ is an interval graph. From Theorems \ref{thm:pdimVSbox} and \ref{thm:main}, we can conclude  that the dimension of a poset whose underlying comparability graph has degeneracy $k$ and maximum degree $\Delta$ is $O(k\log \Delta)$. This is a refinement of the result due to Groenland et al. \cite{GMNS} as the degeneracy of a graph is at most its maximum degree.

\section{Proof of Theorem~\texorpdfstring{\ref{thm:main}}{1}}\label{sec:proof}
\subsection{Preliminaries}\label{sec:prelims}
Given a graph $G$, the \emph{open} and \emph{closed neighborhoods} of a vertex $v$ are denoted by $N_G(v) :=\{u\in V(G):uv\in E(G)\}$, and $N_G[v] :=N_G(v)\cup\{v\}$, respectively.
Let $\pi$ be a total ordering of $V(G)$ and $\pi(u)$ be the position of any vertex $u$ in $\pi$. We write $\pi(u)<\pi(v)$ if $u$ appears before $v$ in $\pi$. For an $A\subseteq V(G)$, let $\pi|_A$ be the restriction of $\pi$ to $A$, and let $(\pi|_A)^{-1}$ be the reverse order of this restriction. We drop the suffix when $A$ is the entire vertex set $V(G)$. 
We construct an interval graph $I_\pi$ with an interval representation $f_{I_\pi}$ as follows. For every $u \in V(G)$, we assign the following interval  in $f_{I_\pi}$. 
\[
 f_{I_\pi}(u)=\left[\pi(u),\,\max_{x\in N_G[u]}\pi(x)\right].
\]
\begin{observation}
\label{ob:interval_supergraph}
    $I_\pi$ is an interval supergraph of $G$. 
\end{observation}
\begin{proof}
From its construction, $I_\pi$ is an interval graph. Let $u,v \in V(G)$ with $\pi(u)<\pi(v)$. If $uv \in E(G)$, then  $f_{I_\pi}(u)$ intersects $f_{I_\pi}(v)$ at the point $\pi(v)$. If $uv \notin E(G)$ then their intervals are disjoint in $f_{I_\pi}$ whenever $\pi(x)<\pi(v)$ for every $x\in N_G[u]$.
\end{proof}
We use the following symmetric form of the  local lemma~\cite{ErdosLovasz}.
\begin{lemma}[\emph{The Local Lemma}, \cite{ErdosLovasz}] \label{lem:local} Let $A_1, \ldots , A_n$ be events in an arbitrary probability space. Suppose that each event $A_i$ is mutually independent of a set of all the other events $A_j$ but at most $d$, and that $Pr[A_i] \leq p$ for all $i \in [n]$. If  $ep(d+1) \leq 1$, then $Pr[\cap _{i=1}^n \overline{A_i}] > 0$.  
\end{lemma}

\subsection{Outline of the proof of Theorem~\ref{thm:main}} 
Consider a graph $G$ with degeneracy $k$ and maximum degree $\Delta$. In Section~\ref{sec:levels}, for each vertex $v$ in $G$, we assign a `level' $\ell(v)$  with the following two properties: (i) $|N_G^h[v]| = O(k)$, where $N_G^h[v] := \{x \in N_G[v]~:~\ell(x) \geq \ell(v)\}$, and (ii) adjacent vertices differ in levels by at most $s$, where $s = O(\log \Delta)$. Let $P$ be a palette of colors with $|P| = O(\Delta^8)$. Let $m$ be a positive integer with $m := O(k \log \Delta)$, denoting total number of rounds. For each round $i \in [m]$, let $M_i$ be a subset of colors of $P$ and $T_i \subseteq \{0, 1, \ldots , s\}$. We say an $O(k)$-sized set $F \subseteq P$ is `good' with respect to $(M_i,T_i)_{i \in [m]}$ if for every color $b \in P$, and for every ordered pair $(\alpha, \beta)$, $0 \leq \alpha,  \beta \leq s$, there is a round $i \in [m]$ such that \begin{equation*}
\begin{aligned}
 b\in M_i,\qquad &M_i\cap(F\setminus\{b\})=\emptyset,\\
 \alpha\in T_i,\qquad &\beta\notin T_i\ \text{if }\beta\ne\alpha. 
\end{aligned}
\end{equation*} In Section \ref{sec:rounds}, we show that there exist $(M_i,T_i)_{i \in [m]}$ such that almost all $F \subseteq P$ with $|F| = O(k)$ are `good' with respect to $(M_i,T_i)_{i \in [m]}$. We now color the vertices of $G$ using colors from $P$ such that for every vertex $v$, (a) no two vertices in $N_G^h[v]$ receive the same color, and (b) $N_G^h[v]$ is a good set with respect to the $(M_i,T_i)_{i \in [m]}$ already obtained. In Section \ref{sec:int_sup}, for each round $i \in [m]$, we construct 2 interval supergraphs of $G$ such that the intersection of these $2m$ interval supergraphs would give $G$ as follows. Consider any $i \in [m]$. We define two orderings $\pi_i$ and $\overline{\pi_i}$ from a $k$-degenerate ordering $\pi$ and then construct the interval supergraphs corresponding to these orderings as explained in Section \ref{sec:prelims}. If the color of a vertex $v$ is in $M_i$ and if  $\ell(v)\mod (s+1) \in T_i$, then $v$ is an `active vertex' with respect to the $i$-th round. In $\pi_i$, first list all the non-active vertices in the order in which they appear in $\pi$ and then list the active vertices in the increasing order of their levels where the vertices within a level are arranged according to the order in which they appear in $\pi$. The ordering $\overline{\pi_i}$ follows the same rules as $\pi_i$ except when it comes to the ordering of the  active vertices  within each level. Within each level, we reverse the ordering  as compared to  $\pi_i$. 

It is shown in Section \ref{sec:int_sup} that the intersection of these interval graphs is indeed the graph $G$. To give a glimpse of how  this argument proceeds, consider $uv \notin E(G)$. Assume $\ell(u) < \ell(v)$ and $v$ got, say, color $b$ in the vertex coloring. We know that no two vertices in $N_G^h[u]$ have received the same color in the given coloring. Suppose no vertex in $N_G^h[u]$ received color $b$. Then, since $N_G^h[u]$ is a good set with respected to $(M_i, T_i)_{i \in [m]}$, there exists a round $i$ where $b \in M_i$ and no vertex in  $N_G^h[u]$ received a color from $M_i$. Therefore, in the ordering $\pi_i$, all the vertices in $N_G^h[u]$ appear before $v$ as they are all inactive vertices. All the remaining neighbors of $u$ too appear before $v$ as they belong to levels lower than $v$. Thus, in the interval supergraph corresponding to the ordering $\pi_i$, $uv$ is a nonedge. 
Now consider the case when a vertex, say, $x$ in $N_G^h[u]$  received color $b$. Let $\alpha := \ell(v) \mod (s+1)$ and $\beta := \ell(x) \mod (s+1)$.  Suppose $\beta \neq \alpha$. Then, consider that $i$-th round where $b \in M_i$, no vertex in $N_G^h[u]$ other than $x$ received a color from $M_i$, and  $\alpha \in T_i$, $\beta \notin T_i$. In the ordering $\pi_i$, all the vertices in $N_G^h[u]$ are hence inactive and appear before $v$ which is active. The remaining neighbors of $u$ which are from levels lower than $v$ also appear before $v$ from the previous argument. Thus, in the interval graph corresponding to $\pi_i$, $uv$ is a nonedge. How do we resolve the case when $\alpha = \beta$ or $\ell(u) = \ell(v)$?  More details follow in Section \ref{sec:int_sup}. 

\subsection{Assigning levels}\label{sec:levels}
In this section we describe the process of assigning levels $\ell(v)$ to each vertex $v$ in  $G$. Consider an  ordering $\pi$ of $V(G)$. An \emph{orientation  of $G$ based on $\pi$} orients an edge from $u$ to $v$, denoted $u \rightarrow v$, if $\pi(u) < \pi(v)$. For a vertex $v$, we define $d^-(v) := |\{x: x \rightarrow v\}|$ and $d^+(v) := |\{y: v \rightarrow y\}|$.

\begin{lemma}\label{lem:levels}
Let $G$ be a graph with maximum degree $\Delta \geq 2$ and degeneracy $k \geq 1$. Then, there is a function $\ell:V(G)\to \mathbb{Z}_{\ge 0}$ such that
\begin{align}
 |\{x\in N_G(v):\ell(x)\ge\ell(v)\}|&\le 9k
                       &&\text{for every }v\in V(G),\label{eq:above}\\
 |\ell(u)-\ell(v)|&\le \lceil\log(4\Delta)\rceil
                       &&\text{for every }uv\in E(G).\label{eq:span}
\end{align}
\end{lemma}

\begin{proof}
Let $\pi$ be a $k$-degenerate ordering of $V(G)$. Consider an orientation of $G$ based on $\pi$. For every vertex $v$ under this orientation, $d^+(v) \leq k$ and $d^-(v) \leq \Delta$. 
We assign an initial weight  $a_0(v)=1$ at each vertex.
At step $j$, a vertex $v$ sends a fraction $1/(4k)$ of its current weight to all vertices $y$ such that $v \to y$ and a fraction $1/(4\Delta)$ of its current weight to all vertices $x$ such that $x \to v$. The new weight is the sum of the amounts it receives in that step. Hence,
\begin{equation}\label{eq:level-update}
 a_{j+1}(v)=\sum_{x~:~x\to v}\frac{a_j(x)}{4k}
             +\sum_{y~:~v\to y}\frac{a_j(y)}{4\Delta}.
\end{equation}
At each step, the total amount sent by all the vertices is equal to the total amount received by all the vertices. Therefore, 
\begin{equation}\label{eq:total-transmitted}
 \underbrace{\sum_{v\in V(G)} a_{j+1}(v)}_{\text{total received}}
 =
 \underbrace{\sum_{v\in V(G)} a_j(v)
 \left(\frac{d^+(v)}{4k}+\frac{d^-(v)}{4\Delta}\right)}_{\text{total sent}} .
\end{equation}
Since $d^+(v) \leq k$ and $d^-(v) \leq \Delta$, we have $\sum_{v\in V(G)} a_{j+1}(v) \le \sum_{v\in V(G)} \frac{a_j(v)}{2}$. Further, $\sum_{v\in V(G)} a_{0}(v) = |V(G)|$.  
Thus, for every vertex $v$ and positive integer $j$,  $0\le a_j(v)\le\sum_{u \in V(G)} a_j(u)\le |V(G)|2^{-j}$. Let  $w(v) :=\sum_{j\ge0}a_j(v)$. This quantity converges and is at least one. Summing~\eqref{eq:level-update} over $j\ge0$ and adding $a_0(v)=1$ gives
\begin{equation}\label{eq:weight}
  w(v)=1+\frac1{4k}\sum_{x~:~x\to v} w(x)
        +\frac1{4\Delta}\sum_{y~:~v\to y}w(y).
\end{equation}
Set $\ell(v) :=\lfloor\log w(v)\rfloor$. If $x\to v$ and $\ell(x)\ge\ell(v)$, then
\begin{equation}\label{eq:weighthalf}
  w(x) \geq 2^{\ell(x)} \ge 2^{\ell(v)}>\frac{w(v)}{2}.
\end{equation}
Let $A := \{x: x \rightarrow v \text{ and } \ell(x) \ge \ell(v)\}$. 
From~\eqref{eq:weight} we know that $w(v) \ge \frac1{4k}\sum_{x~:~x\to v} w(x)$. 
Applying \eqref{eq:weighthalf}, we have $w(v) \ge \frac1{4k}\sum_{x \in A} w(x) > \frac{1}{4k} \cdot |A| \cdot \frac{w(v)}{2} \Rightarrow |A| < 8k$.  
Hence $v$ has fewer than $8k$ neighbors $x$ such that $x \rightarrow v \text{ and } \ell(x) \ge \ell(v)$. Since $d^+(v) \le k$, the total number of vertices in the neighborhood of $v$ in the same or higher level as $v$ is at most $9k$ which proves~\eqref{eq:above}.

For an edge $u\to v$, Equation~\eqref{eq:weight} gives both $w(v)\ge w(u)/(4k)$ and $w(u)\ge w(v)/(4\Delta)$. Recall  that $k\le\Delta$. Thus, for any edge $xy \in E(G)$ with $w(x) \geq w(y)$, we have $w(x)/w(y) \leq 4\Delta$. 
For $a\ge b$ we have $\lfloor a\rfloor-\lfloor b\rfloor\le\lceil a-b\rceil$. Hence, $\ell(x) - \ell(y)  \le \lceil \log w(x) - \log w(y) \rceil \le \lceil \log 4\Delta w(y) - \log w(y) \rceil = \lceil \log 4\Delta \rceil$, which proves~\eqref{eq:span}.  
\end{proof}
Fix these levels. We now introduce some notations which will be followed throughout the rest of Section \ref{sec:proof}. For each vertex $v$, let
\[
  N_G^h[v] := \{x\in N_G[v]:\ell(x)\ge\ell(v)\},
  \qquad r := \min\{\Delta+1,9k+1\}.
\]
Then, $|N_G^h[v]|\le r$. Let $s :=\lceil\log(4\Delta)\rceil+1$. We shall use $\rho(v)$ to denote the \emph{residue} (or remainder) of $\ell(v)$ divided by $s$, i.e., $\rho(v) :=  \ell(v) \mod s$. Thus $\rho(v) \in \{0,\ldots,s-1\}$. The levels of all vertices in $N_G^h[v]$ lie in $[\ell(v),\ell(v)+s-1]$. Levels in this interval have distinct residues whenever they are distinct. 

\subsection{Choosing rounds and coloring the vertices}\label{sec:rounds}
Let $P := (\Delta + 2)^8$. We treat $[P]$ as a palette of colors. For any positive intger $i$, we define the \emph{$i$-th round} to be the tuple $(M_i, T_i)$, where $M_i \subseteq [P]$ be a subset of colors and $T_i \subseteq \{0,1, \ldots , s-1\}$ be a subset of residues. 

Given a family of rounds, call a set $F\subseteq[P]$ \emph{good} with respect to the family if the following holds. For each target color $b\in[P]$ and each ordered pair of residues $(\alpha,\beta)$, there exists a round $i$ in the given family satisfying
\begin{equation}\label{eq:good}
\begin{aligned}
 b\in M_i,\qquad &M_i\cap(F\setminus\{b\})=\emptyset,\\
 \alpha\in T_i,\qquad &\beta\notin T_i\ \text{if }\beta\ne\alpha.
\end{aligned}
\end{equation}
Otherwise, we call $F$ \emph{bad} with respect to the family. 
\begin{lemma}\label{lem:rounds}
Let $m := \lceil67e(r+1)\log(\Delta+2)\rceil$. There is a family of $m$ rounds $(M_i, T_i)_{i \in [m]}$ for which at most a $(\Delta+2)^{-14}$-fraction of the $r$-element subsets of $[P]$ are bad.
\end{lemma}
\begin{proof}
For each $i$, include each color
in $M_i$ independently with probability $p=1/(r+1)$ and each residue
in $T_i$ independently with probability $1/2$.
Fix (i) an $r$-element set $F\subseteq[P]$, (ii) a color $b\in[P]$, and (iii)
residues $\alpha,\beta\in \{0,\ldots,s-1\}$. In a given round, the probability that we include color $b$
and exclude the $|F\setminus\{b\}|$ other colors in $M_i$ is at least
\[
 p(1-p)^r
 =\frac{1}{r+1}\left(1 - \frac{1}{r+1}\right)^{r} = \frac{1}{r+1}\left(\frac{r+1}{r}\right)^{-r} \ge \frac{1}{r+1}\left(e^{\frac{1}{r}}\right)^{-r}
 = \frac{1}{e(r+1)}.
\]
If $\alpha\ne\beta$, the probability of including $\alpha$ and
excluding $\beta$ in $T_i$ is $1/4$. If $\alpha=\beta$, only inclusion is
required, which has probability $1/2$. Thus the probability that $M_i$ and $T_i$ satisfy all the  conditions given in \eqref{eq:good} is at least
$1/(4e(r+1))$. By independence across rounds, the probability that none of the $m$
rounds satisfies the conditions given in \eqref{eq:good} is at most $ \left(1-\frac{1}{4e(r+1)}\right)^m
 $ which is 
\[
\le \exp\!\left(-\frac{m}{4e(r+1)}\right) = \exp\!\left(-\frac{\lceil67e(r+1)\ln{(\Delta+2)}\rceil}{4e(r+1)\ln 2}\right)
 \le (\Delta+2)^{-24}.
\]
The set $F$ is bad if this happens for at least one of the $|P| s^2 =\ (\Delta + 2)^8 s^2$
choices of $(b,\alpha,\beta)$. The union bound therefore gives
\[
 \Pr(F\text{ is bad})\le (\Delta + 2)^8 s^2 (\Delta+2)^{-24}\le (\Delta+2)^{-14},
\]
as $s\le \Delta+2$. 
By linearity of expectation, the expected fraction of bad
$r$-sets is at most $(\Delta+2)^{-14}$. Hence there is a family of the $m$ rounds for which at most a $(\Delta+2)^{-14}$-fraction of the $r$-element subsets are bad.
\end{proof}

Fix the family of rounds from Lemma~\ref{lem:rounds}. To make the estimate for sets of exactly $r$ colors, for every vertex $v$ in $G$ we augment $N_G^h[v]$ to size $r$ with private elements used only for $v$. We give each vertex and each private element a color uniformly and independently at random from the pallette $[P]$.
Let $E_v$ be the event that the augmented set at $v$ either has a repeated color or has $r$ distinct colors that form a bad set. A given pair of elements has the same color with probability $1/(\Delta + 2)^8$.
Thus $\Pr(E_v)$ is
\[
 \le \frac{\binom r2}{(\Delta + 2)^8}+(\Delta+2)^{-14} < \frac{(\Delta+2)^{2}}{2(\Delta+2)^{8}} + \frac{(\Delta+2)^{-6}}{(\Delta+2)^{8}} < \frac{(\Delta+2)^{-6}}{2} + \frac{(\Delta+2)^{-6}}{2} \le(\Delta+2)^{-6}.
\]
We construct a dependency graph to apply Lemma \ref{lem:local} (the local lemma). For each vertex $x$ and each private element $x$ added during padding,
let $X_x$ be the color assigned to $x$. The variables $X_x$ are
mutually independent.  The event
$E_v$ is determined by the variables indexed by the vertices of $N_G^h[v]$
and by the private elements added to $N_G^h[v]$.

Each private element is used in only one padded set. Thus, for
$z\ne v$, the events $E_v$ and $E_z$ can share a variable only if
$X_x$ is used by both events for some vertex $x\in N_G^h[v]\cap N_G^h[z]$.
There are at most $r$ choices for $x\in N_G^h[v]$. For each such $x$, the condition $x\in N_G^h[z]$ implies $x\in N_G[z]$, or equivalently
$z\in N_G[x]$. Hence there are at most $\Delta+1$ choices for $z$.
The resulting bound of $r(\Delta+1)$ includes $z=v$, since $v\in N_G^h[v]$.
Therefore $E_v$ is connected to  at most $r(\Delta+1)-1$ other
events in the dependency graph. 
Since
$r\le\Delta+1$ and $\Delta\ge 1$,
\[
 e\,r(\Delta+1)(\Delta+2)^{-6}
 \le \frac{e(\Delta+1)^2}{(\Delta+2)^6}
 < \frac{e}{(\Delta+2)^4}
 \le \frac{e}{81}<1.
\]

 Therefore, by Lemma \ref{lem:local},  there is a positive probability that none of the events $E_v$ occurs. We fix such an assignment and restrict it to $V(G)$ to obtain the desired vertex coloring. Let $c~:~V(G)\rightarrow [P]$ be one such coloring. For a set $S \subseteq V(G)$, we define $c(S) := \{c(x)~:~x \in S\}$. Thus, for every vertex $u$ in $G$, the coloring $c$ satisfies the following properties: 
\begin{itemize}
    \item[(P1)] no two vertices in $N_G^h[u]$ have the same color, and
    \item[(P2)] for each target color $b\in[P]$ and each ordered pair of residues $(\alpha,\beta)$, $0 \leq \alpha, \beta \leq s-1$, there exists a round $i$ in the family of rounds $(M_j, T_j)_{j \in [m]}$ given by Lemma \ref{lem:rounds} satisfying  
\begin{equation*}
\begin{aligned}
 b\in M_i,\qquad &M_i\cap(c(N_G^h[u])\setminus\{b\})=\emptyset,\\
 \alpha\in T_i,\qquad &\beta\notin T_i \ \text{if }\beta\ne\alpha.
\end{aligned}
\end{equation*}
    
\end{itemize}
\subsection{Constructing the interval supergraphs} \label{sec:int_sup}
We are now at the final stage where we give a $O(k \log \Delta)$-box representation for $G$, where $k$ and $\Delta$ are the degeneracy and maximum degree of $G$, respectively. Let us recall some of the notations and notions we built over the previous sections. Each vertex $v$ has a level $\ell(v)$ associated with it which satisfies Conditions (\ref{eq:above}) and (\ref{eq:span}). We have $\rho(v) \in \{0, 1,  \ldots , s-1\}$ denoting the residue obtained while dividing $\ell(v)$ with $s = \lceil\log(4\Delta)\rceil+1$.  We have $r = \min\{\Delta+1,9k+1\}$ and $|N_G^h[v]| \leq r$, where $N_G^h[v]$ is the set of vertices in the closed neighborhood of $v$ that are at the same level or above as $v$. We have a palette $[P]$ of colors with $P = (\Delta + 2)^8$. There is a coloring $c~:~V(G) \rightarrow [P]$ which satisfies Properties (P1) and (P2) given in Section \ref{sec:rounds} for every vertex $u$ with respect to the rounds $(M_j, T_j)_{j \in [m]}$ given by Lemma \ref{lem:rounds}.

Let $\pi$ be a $k$-degenerate ordering of $V(G)$. Consider the $i$-th round. We say a vertex $v$ is \emph{active} in this round if $c(v)\in M_i$ and $\rho(v)\in T_i$. Otherwise, we call $v$ an \emph{inactive} vertex. Let $A_i$ and $Q_i$ be the sets of active and inactive vertices, respectively, in round $i$. For a level $p$, let $A_i^p$ be the set of active vertices in round $i$ at level $p$, where $p \geq 0$. 
We construct two orderings $\pi_i$ and $\overline{\pi_i}$ from $\pi$ at each round $i$ as follows.
\begin{align*}
 \pi_i &:= \pi|_{Q_i},\ \pi|_{A_i^0},\ \pi|_{A_i^1},\ \pi|_{A_i^2}, \ldots \\
 \overline{\pi_i} &:= \pi|_{Q_i},\ (\pi|_{A_i^0})^{-1},\ (\pi|_{A_i^1})^{-1},\ (\pi|_{A_i^2})^{-1}, \ldots
\end{align*}
The inactive vertices appear first in both the orders, followed by the active blocks of vertices in increasing order of levels. Let $I_{\pi_i}$ and $I_{\overline{\pi_i}}$ be the interval supergraphs with interval representations $f_{I_{\pi_i}}$ and $f_{I_{\overline{\pi_i}}}$, constructed from these two orders $\pi_i$ and $\overline{\pi_i}$ as described in Section \ref{sec:prelims}. 
\begin{lemma}
    \[
 G=\bigcap_{i=1}^m\bigl(I_{\pi_i}\cap I_{\overline{\pi_i}}\bigr)
\]
\end{lemma}
\begin{proof}
   From their construction, for every $i$, $I_{\pi_i}$ and $I_{\overline{\pi_i}}$ are interval supergraphs of $G$. So what is left is to prove that, for every $uv \notin E(G)$,  there exists an $i \in [m]$ such that $uv \notin E(I_{\pi_i})$ or $uv \notin E(I_{\overline{\pi_i}})$. 
Without loss of generality, assume $\ell(u)\le\ell(v)$. We shall now show that there exists an ordering $\pi_i$ or $\overline{\pi_i}$, for some $i \in [m]$, where $u$ and all its neighbors precede $v$ and thus the interval of $u$ does not intersect with the interval of $v$ in $f_{I_{\pi_i}}$ or $f_{I_{\overline{\pi_i}}}$. Let $b = c(v)$, $\alpha = \rho(v)$. Let 
\[
\beta =
\begin{cases}
\rho(w), & \text{if there exists a vertex } w \in N_G^h[u]
           \text{ such that } c(w)=b,\\
\alpha, & \text{otherwise}.
\end{cases}
\]

Applying Property (P2) with the above values of $b, \alpha, \beta$, we get a round $i$ where the vertex $v$ is active. Let $x$ be a neighbor of $u$. If $x \in N_G[u]\setminus N_G^h[u]$, then $\ell(x) < \ell(u) \leq \ell(v)$. Therefore, $x$ precedes $v$ in both $\pi_i$ and $\overline{\pi_i}$. Suppose $x \in N_G^h[u]$. If $c(x) \neq b$, then $x$ is an inactive vertex in round $i$ and thus precedes $v$ in both $\pi_i$ and $\overline{\pi_i}$. Suppose $c(x) = b$. By Property (P1), at most one vertex in $N_G^h[u]$ can receive color $b$ under the coloring $c$. So, from the definition of $\beta$, we have $\beta = \rho(x)$. If $\alpha \neq \beta$, then $x$ is an inactive vertex in round $i$ and thus precedes $v$ in both $\pi_i$ and $\overline{\pi_i}$. Suppose $\alpha = \beta$. Recall that $\alpha = \rho(v) \equiv \ell(v) \pmod s$ and $\beta = \rho(x) \equiv \ell(x) \pmod s$. So we are in the scenario where $\ell(v) \equiv \ell(x) \pmod s$. If $\ell(v) = \ell(x)$, then $x$ precedes $v$ in exactly one of $\pi_i$ or  $\overline{\pi_i}$. 
If $\ell(x) < \ell(v)$, then $x$ precedes $v$ in both $\pi_i$ and   $\overline{\pi_i}$. Can $\ell(x)$ be greater than $\ell(v)$ and yet satisfy  $\ell(v) \equiv \ell(x) \pmod s$? In this case, $x \neq u$ as $\ell(u) \leq \ell(v)$. Therefore $x \in N_G(u)$. This case is not possible as, by equation \eqref{eq:span}, the levels of all vertices in $N_G^h(u)$ (in particular $x$) lie in $[\ell(u), \ell(u) + s - 1]$. This completes the proof. 
\end{proof}
\section*{Declaration of generative AI use}
The two authors have been working together on boxicity and related dimensional parameters of graphs and posets for about a decade. Theorem~\ref{thm:main} addresses a related open question raised in the doctoral thesis of the first author. The proof of Theorem~\ref{thm:main} was given by ChatGPT-6.2 Astra. This manuscript was written by the authors with AI tools used only for minor editing tasks. The authors take full responsibility for the accuracy of its contents.

\bibliographystyle{plain}
\bibliography{references}
\end{document}